\documentclass[11pt]{article}

\usepackage[T1]{fontenc}
\usepackage{indentfirst}
\usepackage[english]{babel}
\usepackage{tikz-cd}
\usepackage[a4paper,margin=2.8cm]{geometry}
\usepackage{amsmath,amssymb,amsthm,mathtools}
\usepackage[colorlinks=true,allcolors=blue]{hyperref}
\newtheorem{maintheorem}{Theorem}

\newtheorem{theorem}{Theorem}[section]
\newtheorem*{classicaltheorem}{Hopf algebra form of the Shirshov--Witt theorem}
\newtheorem{proposition}[theorem]{Proposition}
\newtheorem{lemma}[theorem]{Lemma}
\newtheorem{corollary}[theorem]{Corollary}
\theoremstyle{definition}
\newtheorem{definition}[theorem]{Definition}
\newtheorem{remark}[theorem]{Remark}
\newtheorem{example}[theorem]{Example}

\newcommand{\gr}{\operatorname{gr}}

\newcommand{\T}{T}

\newcommand{\SSym}{\mathfrak{S}\mathit{Sym}}
\newcommand{\LR}{\mathit{LR}}

\newcommand{\NSym}{\mathcal{N}\!\mathit{Sym}}
\newcommand{\QSym}{\mathcal{Q}\mathit{Sym}}

\newcommand{\WQSym}{\mathit{WQSym}}
\newcommand{\MQSym}{\mathit{MQSym}}
\newcommand{\PQSym}{\mathit{PQSym}}
\newcommand{\SQSym}{\mathit{SQSym}}

\title{A generalization of the Shirshov-Witt theorem}
\author{B.-F. Yu, G.-S. Zhou}
\date{}

\newcommand{\Addresses}{{%
  \bigskip
  \footnotesize

  B.-F. Yu, \textsc{School of Mathematics and Statistics, Ningbo University, Ningbo 315211, China}\par\nopagebreak
  \textit{E-mail address}: \texttt{yubofan59@gmail.com}

  \medskip

  G.-S. Zhou, \textsc{School of Mathematics and Statistics, Ningbo University, Ningbo 315211, China}\par\nopagebreak
  \textit{E-mail address}: \texttt{zhouguisong@nbu.edu.cn}
}}

\makeatletter
\newcommand{\subjclass}[2][1991]{%
	\let\@oldtitle\@title%
	\gdef\@title{\@oldtitle\footnotetext{#1 \emph{Mathematics Subject Classification.} #2}}%
}
\newcommand{\keywords}[1]{%
	\let\@@oldtitle\@title%
	\gdef\@title{\@@oldtitle\footnotetext{\emph{Key words and phrases.} #1.}}%
}
\makeatother


\begin{document}

\maketitle

\begin{abstract}
We show that every one-sided coideal subalgebra of a free connected
graded Hopf algebra is itself free. This generalizes a Hopf algebra
form of the classical Shirshov--Witt theorem on free Lie algebras
beyond the cocommutative setting. Dually, every quotient coalgebra
of a cofree connected graded Hopf algebra by a coideal that is also
a one-sided ideal is itself cofree. Both results hold over an
arbitrary base field, without any homogeneity assumption on
the subalgebras or coideals.
\end{abstract}

\section{Introduction}
A \emph{connected graded Hopf algebra} is a Hopf algebra $H=\bigoplus_{n\geq0}H_n$ such that its structure maps preserve the grading and the zeroth component $H_0$ is one-dimensional. Such Hopf algebras arise naturally in combinatorics, where (co)multiplication encodes the (dis)assembly of combinatorial objects. This viewpoint goes back to Joni and Rota \cite{JR79}. Many of the resulting Hopf algebras are free as algebras, cofree as coalgebras, or both.

For example, the Hopf algebra $\NSym$ of noncommutative symmetric functions is free as an algebra \cite{ABS06}, whereas the Hopf algebra $\QSym$ of quasi-symmetric functions is cofree as a coalgebra \cite{MR95}. The Malvenuto--Reutenauer Hopf algebra $\SSym$ of permutations and the Loday--Ronco Hopf algebra $\LR$ of planar binary trees are both free and cofree \cite{MF05,MF06,LR98}. Other free examples include the Hopf algebras $\WQSym$ and $\MQSym$ of word and matrix quasi-symmetric functions \cite{BZ09,DHT02}, the Hopf algebra $\PQSym$ of parking quasi-symmetric functions, and the Schr\"oder Hopf algebra $\SQSym$ of parking quasi-ribbons \cite{NT07}.

The Hopf algebras $\LR$ and $\SSym$ are also self-dual as graded Hopf algebras \cite{MF06,MF05}. More generally, Foissy proved that every locally finite connected graded Hopf algebra that is both free as an algebra and cofree as a coalgebra is self-dual \cite{Foi12}.
Another phenomenon is that combinatorial Hopf algebras are frequently related by natural graded Hopf algebra embeddings, as illustrated by the following diagram \cite{Gir12,NT06,NT07,NTW10}:
\[
    \begin{tikzcd}[column sep=1.6em, row sep=2em]
        \NSym \arrow[r, hook] &
        \LR \arrow[r, hook] &
        \SSym \arrow[r, hook] \arrow[d, hook] &
        \WQSym \arrow[r, hook] & \MQSym \\
        & \SQSym \arrow[r, hook] & \PQSym & &
    \end{tikzcd}
\]
Every Hopf algebra displayed here is free as an algebra, and all except $\NSym$ are noncocommutative \cite{MF05,MF06,BZ09,DHT02,NT07}. These examples suggest an inheritance phenomenon and lead to the following question: over an arbitrary field (of characteristic zero), is every Hopf subalgebra of a free connected graded Hopf algebra itself free as an algebra?

The classical Shirshov--Witt theorem provides an answer in the cocommutative case in characteristic zero. Proved independently by Shirshov \cite{Sh53} and Witt \cite{Wi56}, it states that every Lie subalgebra of a free Lie algebra over an arbitrary field is free. In characteristic zero, it has the following Hopf algebra form.

\begin{classicaltheorem}
Let $H=\bigoplus_{n\geq0}H_n$ be a cocommutative connected graded Hopf algebra over a field of characteristic zero. If $H$ is free as an algebra, then every Hopf subalgebra $K\subseteq H$ is free as an algebra.
\end{classicaltheorem}
Indeed, the Cartier--Milnor--Moore theorem \cite{MM65} identifies
$H$ with the universal enveloping algebra $U(P(H))$ of the Lie algebra
$P(H)$ of primitive elements of $H$. Thus a homogeneous basis of
$Q(H)=\mathfrak m/\mathfrak m^2$, where
$\mathfrak m=\bigoplus_{n\geq1}H_n$, admits homogeneous representatives
in $P(H)$. Since $H$ is free as an algebra, these representatives
freely generate $H$ by the proof of Lemma~\ref{thm:graded-specialization}.
Let $V$ be their span, and equip the tensor algebra $T(V)$ with
the Hopf algebra structure in which every element of $V$ is primitive.
Then $H\cong T(V)\cong U(L(V))$ as graded Hopf algebras,
where $L(V)$ is the free Lie algebra on $V$.
The Cartier--Milnor--Moore theorem also identifies $K$ with $U(P(K))$.
By the Shirshov--Witt theorem, the Lie subalgebra
$P(K)\subseteq L(V)$ is free, so $K$ is free as an associative algebra.

Shtern \cite{Sht86} and Mikhalev \cite{Mi85} generalized the Shirshov--Witt theorem to Lie superalgebras and color Lie superalgebras, respectively. Kharchenko proved a braided Hopf algebra version: every right categorical right coideal subalgebra of a braided tensor Hopf algebra freely generated by primitive elements is free as an algebra \cite[Theorem 3.1]{Kh05}.

Our first main result answers the question above and extends the conclusion to one-sided coideal subalgebras, without assuming cocommutativity or characteristic zero.
\begin{maintheorem}\label{thm:intro-free}
Let $H=\bigoplus_{n\geq0}H_n$ be a connected graded Hopf algebra which is free as an algebra. Then every left or right coideal subalgebra $K\subseteq H$ is free as an algebra.
In particular, every Hopf subalgebra of $H$ is free as an algebra.
\end{maintheorem}
Here $K$ need not be homogeneous, and $H$ need not be generated by primitive elements. The latter distinguishes Theorem~\ref{thm:intro-free} from Kharchenko's braided result, whose ambient algebra is freely generated by primitive elements \cite[Theorem 3.1]{Kh05}.

The proof combines Cohn's theory of the weak algorithm \cite{Co85} with a relative PBW theorem of the second-named author \cite[Theorem~4.3]{Zh24}. Cohn's freeness criterion relates algebraic freeness to the weak algorithm, while his inheritance theorem gives conditions under which subalgebras inherit that algorithm. The relative PBW theorem provides module bases over homogeneous coideal subalgebras via a combinatorial construction based on Lyndon words, extending earlier results for homogeneous Hopf subalgebras \cite{LZ22, ZSL20}. These bases yield the left closedness of subalgebras required by Cohn's inheritance theorem.

We next consider the dual question of whether cofreeness is inherited by quotients. Recall that a connected coalgebra is called \emph{cofree} if it is isomorphic as a coalgebra to the tensor coalgebra $T^c(V)=\bigoplus_{n\geq0}V^{\otimes n}$ for some vector space $V$, with comultiplication given by deconcatenation of simple tensors. Among the combinatorial Hopf algebras discussed above, there are natural graded Hopf algebra epimorphisms \cite{MF06}
\[
\SSym\twoheadrightarrow\LR^\#\twoheadrightarrow\QSym,
\]
and all three Hopf algebras are cofree as coalgebras.

Our second main result establishes a dual version of Theorem~\ref{thm:intro-free}, showing that cofreeness is inherited by quotients by coideals that are also one-sided ideals.
\begin{maintheorem}\label{thm:intro-cofree}
Let $H=\bigoplus_{n\geq0}H_n$ be a connected graded Hopf algebra which is cofree as a coalgebra. If $I\subseteq H$ is a coideal which is also a left or right ideal, then $H/I$ is cofree as a coalgebra.
In particular, every quotient Hopf algebra of $H$ is cofree as a coalgebra.
\end{maintheorem}
Here $I$ need not be homogeneous. In the locally finite case, we deduce Theorem~\ref{thm:intro-cofree} from Theorem~\ref{thm:intro-free} using graded duality and a filtration argument. In the general case, we prove that there exists a family of locally finite homogeneous Hopf subalgebras, each of which is cofree as a coalgebra, directed under inclusion and with union $H$ (Proposition~\ref{lem:cofree-locally-finite-approximation}). The locally finite case gives the cofreeness of their images in $H/I$. Since cofreeness is preserved under directed unions of connected coalgebras (Proposition~\ref{lem:directed-union-cofree}), $H/I$ is cofree.

The paper is organized as follows. Section~\ref{sec:freeness} proves Theorem~\ref{thm:intro-free}. Subsection~\ref{sec:cohn-criterion} presents Cohn's freeness criterion. Subsection~\ref{subsec:cohn-inheritance} recalls Cohn's inheritance theorem and establishes a criterion for the left closedness of subalgebras. Subsection~\ref{subsec:proof-theorem-a} applies the relative PBW theorem to complete the proof. Section~\ref{sec:dual-main-results} proves Theorem~\ref{thm:intro-cofree}. Subsection~\ref{subsec:cofree-directed-unions} studies cofree coalgebras. Subsection~\ref{subsec:cofree-locally-finite} treats the locally finite case by graded duality. Subsection~\ref{subsec:proof-theorem-b} constructs locally finite approximations to complete the proof.
\par\medskip
\noindent\textbf{Notation and conventions.}
We use the following notation and conventions throughout the paper. Let $\Bbbk$ denote a field of arbitrary characteristic. All vector spaces, algebras, and coalgebras are over $\Bbbk$, and all unadorned tensor products are taken over $\Bbbk$. Unless otherwise stated, all gradings and filtrations are indexed by the set of natural numbers $\mathbb N=\{0,1,2,\ldots\}$, and all filtrations are increasing and exhaustive.

\section{Freeness of coideal subalgebras}\label{sec:freeness}

In this section, we study when subalgebras of free connected graded
Hopf algebras remain free as algebras. Our main result is
Theorem~\ref{thm:intro-free}. The proof uses Cohn's theory of
the weak algorithm, including his freeness criterion and
inheritance theorem, together with a relative PBW theorem for homogeneous coideal subalgebras and a filtration argument.

\subsection{Cohn's freeness criterion}\label{sec:cohn-criterion}

To prove Theorem~\ref{thm:intro-free}, we need a way to transfer freeness from an
algebra to its subalgebras.  Cohn's criterion allows us to
establish freeness by verifying the weak algorithm for a suitable
filtration. 
The criterion was established in \cite{Co61,Co63}. The definitions
and formulation used here follow Cohn's monograph \cite[Chapter~2]{Co85}.

Let $R$ be a filtered algebra with filtration $(F_nR)_{n\geq0}$. We call $R$ \emph{connected} if $F_0R=\Bbbk1$. The \emph{associated graded algebra} of $R$ is
\[
\gr R:=\bigoplus_{n\geq0}F_nR/F_{n-1}R,
\qquad F_{-1}R:=0,
\]
with multiplication induced by that of $R$.
For a subalgebra $K\subseteq R$ equipped with the induced filtration, the inclusion $K\hookrightarrow R$ induces an injective graded algebra map $\gr K\hookrightarrow\gr R$.
We therefore identify $\gr K$ with a homogeneous subalgebra of $\gr R$.

The filtration defines a degree function $d:R\to\mathbb N\cup\{-\infty\}$ by
\[
    d(0)=-\infty,
    \qquad
    d(a)=\min\{n\mid a\in F_nR\}
    \quad(a\neq0).
\]
A family $(a_\lambda)_{\lambda\in \Lambda}$ of elements of $R$ is called \emph{right
$d$-dependent} if some $a_\lambda$ is zero, or if there exists a finitely
supported family $(b_\lambda)_{\lambda\in \Lambda}$ of elements of $R$, not all zero,
such that
\[
    d\left(\sum_{\lambda\in \Lambda} a_\lambda b_\lambda\right)
    <\max_{b_\lambda\neq0}\{d(a_\lambda)+d(b_\lambda)\}.
\]
An element $a\in R$ is called \emph{right $d$-dependent on} a family
$(a_\lambda)_{\lambda\in \Lambda}$ if $a=0$, or if there exists a finitely supported
family $(b_\lambda)_{\lambda\in \Lambda}$ of elements of $R$ such that
\[
    d\left(a-\sum_{\lambda\in \Lambda} a_\lambda b_\lambda\right)<d(a),
    \qquad
    d(a_\lambda)+d(b_\lambda)\leq d(a)\quad\text{whenever }b_\lambda\neq0.
\]

\begin{definition}\label{def:weak-basis}
Let $R$ be a connected filtered algebra. A \emph{weak algebra basis} of $R$ is a family $X=(x_\lambda)_{\lambda\in \Lambda}$ of
elements of $R$ such that:
\begin{enumerate}
    \item For every $\lambda\in \Lambda$, we have $d(x_\lambda)>0$.
    \item The family $X$ generates $R$ as an algebra.
    \item For every $\lambda\in \Lambda$, $x_\lambda$ is not right $d$-dependent on the family
    $(x_\mu)_{\mu\in \Lambda\setminus\{\lambda\}}$.
\end{enumerate}
\end{definition}

\begin{remark}\label{rem:weak-basis-construction}
Every connected filtered algebra $R$ admits a weak algebra basis \cite[Section~2.4]{Co85}. Indeed, it can be constructed degree by degree as follows. For each $n\geq1$, set
\[
    D_n:=F_{n-1}R+
    \sum_{\substack{i,j\geq1\\i+j=n}}F_iR\,F_jR
    \subseteq F_nR.
\]
Choose a family $X_n=(x_\lambda)_{\lambda\in \Lambda_n}$ of elements of $F_nR$ whose residue classes form a basis of $F_nR/D_n$.
Taking the index sets $\Lambda_n$ to be pairwise disjoint, put $\Lambda=\bigcup_{n\geq1}\Lambda_n$.
Then the family $X=(x_\lambda)_{\lambda\in \Lambda}$ is a weak algebra basis of $R$.
Both the bases of the quotients $F_nR/D_n$ and their representatives
may be chosen in different ways, so a weak algebra basis is not
unique in general.  If $R=\bigoplus_{n\geq0}R_n$ is a connected graded algebra, we view it as a filtered algebra via its degree filtration $F_nR=\bigoplus_{i=0}^n R_i$ for $n\geq0$. In this case, the representatives may be chosen homogeneous,
with $x_\lambda\in R_n$ for every $\lambda\in \Lambda_n$ and $n\geq1$.
\end{remark}

\begin{definition}\label{def:weak-algorithm}
A connected filtered algebra $R$ satisfies the \emph{weak algorithm} if for every
right $d$-dependent family $(a_\lambda)_{\lambda\in \Lambda}$ indexed by a totally ordered set $\Lambda$ and  satisfying
\[
    d(a_\lambda)\leq d(a_\mu)\qquad(\lambda<\mu),
\]
there exists $\lambda\in \Lambda$ such that $a_\lambda$ is right $d$-dependent on the family $(a_\mu)_{\mu<\lambda}$.
\end{definition}

\begin{theorem}[Cohn's freeness criterion {\cite[Chapter~2, Theorem~4.1 and Proposition~4.2]{Co85}}]\label{thm:Cohn-criterion}
The following statements are equivalent for a connected filtered algebra $R$.
\begin{enumerate}
    \item[(1)] The algebra $R$ satisfies the weak algorithm.
    \item[(2)] Every weak algebra basis $X=(x_\lambda)_{\lambda\in \Lambda}$ of $R$ freely
    generates $R$ and satisfies
   \begin{equation}\label{eq:Cohn-formal-filtration}
        F_nR=\operatorname{span}\left\{
            x_{\lambda_1}\cdots x_{\lambda_r}\;\middle|\;
            r\geq0,\ \lambda_1,\ldots,\lambda_r\in \Lambda,\
            \sum_{j=1}^r d(x_{\lambda_j})\leq n
        \right\}
        \qquad(n\geq0).
    \end{equation}
    \item[(3)] There exists a family $X=(x_\lambda)_{\lambda\in \Lambda}$ of elements of $R$ with $d(x_\lambda)>0$ for every $\lambda\in \Lambda$
    which freely generates $R$ and satisfies formula~\eqref{eq:Cohn-formal-filtration}.
\end{enumerate}
\end{theorem}

\begin{remark}\label{rem:filtration}
A connected filtered algebra may be free as an  algebra
without satisfying the weak algorithm for its given filtration.
For example, the polynomial algebra $R=\Bbbk[x]$ is clearly free as an algebra. Equip $R$ with the connected filtration
\[
    F_nR:=\operatorname{span}\{1,x,\ldots,x^{2n}\}
    \qquad(n\geq0).
\]
Then the pair $X=(x,x^2)$, a family indexed by $\{1,2\}$, is a
weak algebra basis of $R$.  However, $X$ does not freely generate
$R$, since its terms satisfy the relation $x^2=x\cdot x$.
By Theorem~\ref{thm:Cohn-criterion}, $R$ therefore does not satisfy
the weak algorithm for this filtration.
\end{remark}

For a vector space $V$, let $\T(V)=\bigoplus_{n\geq0}V^{\otimes n}$ be the tensor algebra on $V$. It is a free algebra. If $V$ is graded, then $\T(V)$ is graded by total degree: a tensor $v_1\otimes\cdots\otimes v_r$ of homogeneous elements has degree $\deg v_1+\cdots+\deg v_r$, and $1$ has degree zero. For a connected graded algebra $R=\bigoplus_{n\geq0}R_n$, put $\mathfrak m:=\bigoplus_{n\geq1}R_n$ and set
\[
Q(R):=\mathfrak m/\mathfrak m^2.
\]
The graded vector space $Q(R)$ is called the \emph{space of indecomposables} of $R$.

\begin{lemma}\label{thm:graded-specialization}
For a connected graded algebra $R$, the following statements are equivalent:
\begin{enumerate}
\item[(1)] $R$ is free as an algebra.
\item[(2)] $R\cong\T(Q(R))$ as graded algebras.
\item[(3)] $R$ satisfies the weak algorithm with respect to its degree filtration.
\end{enumerate}
\end{lemma}
\begin{proof}
Put $V=Q(R)$.
Under (2), a homogeneous basis of $V$ gives a free generating family of $R$ consisting of elements of positive degree. It is easy to check that this family satisfies formula~\eqref{eq:Cohn-formal-filtration} for the degree filtration $F_nR=\bigoplus_{i=0}^n R_i$ $(n\geq0)$. Theorem~\ref{thm:Cohn-criterion} therefore yields (3). The implication $(3)\Rightarrow(1)$ also follows from Theorem~\ref{thm:Cohn-criterion}.

We now prove $(1)\Rightarrow(2)$.
Choose a homogeneous weak algebra basis $X=(x_\lambda)_{\lambda\in\Lambda}$ of $R$ as in Remark~\ref{rem:weak-basis-construction}.
By construction, $(\bar x_\lambda)_{\lambda\in\Lambda}$ is a basis of $V$, where $\bar x_\lambda$ is the coset of $x_\lambda$ in $V$.
Define a linear map $\sigma:V\to R$ by $\sigma(\bar x_\lambda)=x_\lambda$ for every $\lambda\in\Lambda$.
This map is graded, has image in $\mathfrak m$, and extends uniquely to a graded algebra map
\[
\phi:\T(V)\to R.
\]
Since $X$ generates $R$ as an algebra, $\phi$ is surjective.

It remains to show injectivity of $\phi$. To this end, let $\varepsilon:R\to\Bbbk$ be the degree-zero projection, choose a free generating set $Y$ of $R$, and put $z_y=y-\varepsilon(y)1$ for $y\in Y$.
The assignments $y\mapsto y-\varepsilon(y)1$ and $y\mapsto y+\varepsilon(y)1$ extend to inverse automorphisms of $R$, so $(z_y)_{y\in Y}$ freely generates $R$.
For each $r\geq1$, the words in the $z_y$ of length at least $r$ form a basis of $\mathfrak m^r$.
In particular, $(\bar z_y)_{y\in Y}$ is a basis of $V$, where $\bar z_y=z_y+\mathfrak m^2$.

Suppose that $0\ne u\in\ker\phi$, and write $u=\sum_{r\geq0}u_r$ with $u_r\in V^{\otimes r}$.
Applying $\varepsilon$ to $\phi(u)=0$ gives $u_0=0$.
Let $\ell\geq1$ be minimal such that $u_\ell\ne0$.
Let $\phi_\ell:V^{\otimes\ell}\to\mathfrak m^\ell/\mathfrak m^{\ell+1}$ be the map induced by $\phi$.
Since $\phi(u_r)\in\mathfrak m^r$ for every $r\geq0$, we have $\phi(u)\in\mathfrak m^\ell$ and
\[
\phi_\ell(u_\ell)=\phi(u)+\mathfrak m^{\ell+1}=0.
\]
Since $\sigma(\bar z_y)\equiv z_y\pmod{\mathfrak m^2}$, we have
\[
\phi_\ell(\bar z_{y_1}\otimes\cdots\otimes\bar z_{y_\ell})
=z_{y_1}\cdots z_{y_\ell}+\mathfrak m^{\ell+1}.
\]
Thus $\phi_\ell$ maps a basis bijectively onto a basis, so $\phi_\ell$ is a bijection. It follows that $u_\ell=0$, a contradiction. Hence $\phi$ is a graded algebra isomorphism.
\end{proof}

\begin{proposition}\label{lem:lift-tensor}
Let $R$ be a connected filtered algebra such that $\gr R$ satisfies the weak algorithm with respect to its degree filtration. Then $R$ satisfies the weak algorithm.
\end{proposition}
	\begin{proof}

		Put $V:=Q(\gr R)$. By Lemma~\ref{thm:graded-specialization}, there is
		a graded algebra isomorphism
		\[
		\phi:\T(V)\xrightarrow{\sim}\gr R.
		\]
		Equip $V$ and $\T(V)$ with their degree filtrations.
		Clearly, we may choose a filtered linear map $\sigma:V\to R$ such that $\gr\sigma=\phi|_V$.
		By the universal property of the tensor algebra, $\sigma$ extends
		uniquely to a filtered algebra homomorphism
		\[
		\psi:\T(V)\longrightarrow R.
		\]
		Readily, $\gr\psi=\phi$ under the canonical identification $\gr\T(V)\cong\T(V)$.
		Since $\gr\psi=\phi$ is an isomorphism, $\psi$ is a filtered
		algebra isomorphism. Consequently, the images under $\psi$ of a
		homogeneous basis of $V$ form a free generating family of $R$ satisfying formula~\eqref{eq:Cohn-formal-filtration}.
		Theorem~\ref{thm:Cohn-criterion} now implies that $R$ satisfies
		the weak algorithm.
	\end{proof}

\subsection{Cohn's inheritance theorem}\label{subsec:cohn-inheritance}
We now recall Cohn's theorem on when subalgebras of connected filtered algebras inherit the weak algorithm with respect to the induced filtration.

\begin{definition}\label{def:left-closed}
Let $R$ be an algebra. We say that a subalgebra $K\subseteq R$ is
\emph{left closed in $R$} if, for every family $(u_\lambda)_{\lambda\in \Lambda}$ of
elements of $K$ which is left linearly independent over $R$ and every
finitely supported family $(r_\lambda)_{\lambda\in \Lambda}$ of elements of $R$,
the condition
\[
    \sum_{\lambda\in \Lambda} r_\lambda u_\lambda\in K
\]
implies that $r_\lambda\in K$ for every $\lambda\in \Lambda$.
\end{definition}

\begin{theorem}[Cohn's inheritance theorem {\cite[Chapter~2, Corollary~3.4]{Co85}}]\label{thm:Cohn-inheritance}
Let $R$ be a connected filtered algebra satisfying the weak
algorithm, and let $K\subseteq R$ be a subalgebra with the induced
filtration.  If $\gr K$ is left closed in $\gr R$, then $K$ satisfies
the weak algorithm.
\hfill $\Box$
\end{theorem}

The following lemma provides a key ingredient in the proof of
Theorem~\ref{thm:intro-free}: it establishes the left closedness needed
to apply Theorem~\ref{thm:Cohn-inheritance}.

\begin{lemma}\label{lem:module-closed}
Let $R$ be an algebra and $K\subseteq R$ a subalgebra.  Suppose that
$R$ has a basis $\mathcal B$ as a right $K$-module with
$1_R\in\mathcal B$.  Then $K$ is left closed in $R$.
\end{lemma}
\begin{proof}
Let $(u_\lambda)_{\lambda\in\Lambda}$ be a family of elements of $K$ which is left linearly independent over $R$, and let $(r_\lambda)_{\lambda\in\Lambda}$ be a finitely supported family of elements of $R$ such that $\sum_{\lambda\in\Lambda}r_\lambda u_\lambda\in K$.
Since $1_R\in\mathcal B$, for each $\lambda\in\Lambda$ we may write uniquely
\[
r_\lambda=a_\lambda+
\sum_{b\in\mathcal B\setminus\{1_R\}}b\,a_{b,\lambda},
\qquad a_\lambda,a_{b,\lambda}\in K,
\]
where only finitely many coefficients are nonzero. Then
\[
\sum_{b\in\mathcal B\setminus\{1_R\}}
 b\left(\sum_{\lambda\in\Lambda}a_{b,\lambda}u_\lambda\right)
=\sum_{\lambda\in\Lambda}r_\lambda u_\lambda
-\sum_{\lambda\in\Lambda}a_\lambda u_\lambda\in K.
\]
By uniqueness of the right $K$-module expansion,
$\sum_{\lambda\in\Lambda}a_{b,\lambda}u_\lambda=0$ for every $b\in\mathcal B\setminus\{1_R\}$.
Left linear independence over $R$ gives $a_{b,\lambda}=0$. Hence $r_\lambda=a_\lambda\in K$ for every $\lambda\in\Lambda$.
\end{proof}

\begin{example}\label{rem:module-basis-containing-one}
The assumption $1_R\in\mathcal B$ in Lemma~\ref{lem:module-closed} does not follow from module freeness alone, even for finitely generated algebras. To see this, let $L=L_{\Bbbk}(1,2)$ be the Leavitt algebra over $\Bbbk$ (see \cite[Section~1.1]{AAS17}), generated by $x_1,x_2,y_1,y_2$ subject to
\[
y_ix_j=\delta_{ij}\quad(1\leq i,j\leq2),
\qquad x_1y_1+x_2y_2=1.
\]
Set
\[
K=L\times\Bbbk,\qquad
R=\bigl(L[\epsilon]/(\epsilon^2)\bigr)\times\Bbbk,
\]
where $\epsilon$ is central, and identify $K$ with its natural image in $R$.
The defining relations of $L$ give the unique expressions
\[
\begin{aligned}
(a+\epsilon b,c)&=(y_1+\epsilon y_2,1)(x_1a+x_2b,c),\\
(a+\epsilon b,c)&=(ay_1+by_2,c)(x_1+\epsilon x_2,1)
\end{aligned}
\qquad(a,b\in L,\ c\in\Bbbk).
\]
Thus $\{(y_1+\epsilon y_2,1)\}$ is a right $K$-module basis of $R$, and $\{(x_1+\epsilon x_2,1)\}$ is a left $K$-module basis of $R$. Neither side, however, admits a basis containing $1_R$. Indeed,
\[
R/K1_R\cong P:=L\times0
\]
as left and right $K$-modules. We have $Pe=eP=0$ for $e=(0,1)\in K$, so $P$ is not free as a left or right $K$-module. If $R$ admitted a $K$-module basis containing $1_R$, deleting $1_R$ and passing to the quotient would give a basis of $P$, a contradiction.
\end{example}

\subsection{Proof of Theorem~\ref{thm:intro-free}}\label{subsec:proof-theorem-a}
To prove Theorem~\ref{thm:intro-free}, we use a relative PBW theorem proved by the second-named author to verify the left closedness hypothesis in Cohn's inheritance theorem.

\begin{theorem}[{\cite[Theorem~4.3]{Zh24}}]\label{prop:zhou-relative-pbw}
Let $H$ be a connected graded Hopf algebra, and
$A\supseteq B$ be homogeneous left or right coideal subalgebras
of $H$. Then there exist a family $\{z_\xi\}_{\xi\in\Xi}$ of
homogeneous elements of positive degree, a height function
$h:\Xi\to\mathbb N_\infty:=\mathbb N\cup\{\infty\}$ with
$h(\xi)\geq2$ for all $\xi\in\Xi$, and a total order $<$ on $\Xi$
such that the set
\begin{equation}\label{eq:relative-pbw-monomials}
    \mathcal P(A/B)
    :=\left\{
        z_{\xi_1}^{r_1}\cdots z_{\xi_m}^{r_m}
        \;\middle|\;
        \begin{gathered}
            m\geq0,\quad \xi_1<\cdots<\xi_m,\\
            \xi_i\in\Xi,\quad r_i\in\mathbb N,\quad r_i<h(\xi_i)
\end{gathered}
    \right\}
\end{equation}
forms a basis of $A$ both as a left $B$-module and as a right
$B$-module. In the case that $\Bbbk$ is of characteristic zero, one can take $h(\xi)=\infty$
for every $\xi\in\Xi$.
\hfill $\Box$
\end{theorem}

Let $H$ be a filtered Hopf algebra and $K\subseteq H$ a left
(resp.\ right) coideal subalgebra, equipped with the induced
filtration. It is standard that $\gr K$ is naturally a
homogeneous left (resp.\ right) coideal subalgebra of $\gr H$.

\begin{corollary}\label{cor:left-closed}
Let \(H\) be a connected filtered Hopf algebra, and let
\(K\subseteq H\) be a left or
right coideal subalgebra. Then
\(\operatorname{gr}K\) is left closed in \(\operatorname{gr}H\).
\end{corollary}

\begin{proof}
By Theorem~\ref{prop:zhou-relative-pbw},
\(\operatorname{gr}H\) has a basis \(\mathcal P(\operatorname{gr}H/\operatorname{gr}K)\) as a right
\(\gr K\)-module with
\( 1_{\gr H}\in \mathcal P(\operatorname{gr}H/\operatorname{gr}K). \)
Lemma~\ref{lem:module-closed} then shows that
\(\operatorname{gr}K\) is left closed in \(\operatorname{gr}H\).
\end{proof}

\begin{proof}[Proof of Theorem~\ref{thm:intro-free}]
Let $K\subseteq H$ be a left or right coideal subalgebra. Equip $H$ with its degree filtration and $K$ with the induced filtration. By Lemma~\ref{thm:graded-specialization}, $H$ satisfies the weak algorithm. By Corollary~\ref{cor:left-closed}, $\gr K$ is left closed in $\gr H$. Theorem~\ref{thm:Cohn-inheritance} therefore implies that $K$ satisfies the weak algorithm. By Theorem~\ref{thm:Cohn-criterion}, $K$ is free as an algebra.
\end{proof}

\begin{remark}
Theorem~\ref{thm:intro-free} and Kharchenko's result
\cite[Theorem~3.1]{Kh05} concern different classes of ambient graded
Hopf algebras. Both proofs use Cohn's theory of the weak algorithm
and a standard filtration argument to reduce the problem to
verifying left closedness for homogeneous one-sided coideal
subalgebras. The difference lies in how left closedness is
established. More specifically, Kharchenko considers right
categorical right coideal subalgebras of a braided tensor Hopf
algebra freely generated by primitive elements. In the homogeneous
case, he proves left closedness directly using the
comultiplication, a canonical pairing, and induction on degree.
In this paper, we treat arbitrary free connected graded Hopf algebras,
without assuming that they are generated by primitive elements.
Lemma~\ref{lem:module-closed} separates out a general
module-theoretic criterion for left closedness of subalgebras, while
Theorem~\ref{prop:zhou-relative-pbw} supplies the required
right module basis containing the unit.
\end{remark}

\section{Cofreeness of quotient coalgebras}\label{sec:dual-main-results}

This section is devoted to the dual question of when quotient coalgebras
of cofree connected graded Hopf algebras remain cofree as coalgebras.
Our main result is Theorem~\ref{thm:intro-cofree}.
The proof uses Theorem~\ref{thm:intro-free}, graded duality,
and a filtration argument in the locally finite case,
and a directed union argument to pass to the general case.

A coalgebra $C$ is called \emph{connected} if its coradical, the sum of
	its simple subcoalgebras, is one-dimensional. For a connected coalgebra $C$, we denote its unique group-like
	element by $1$ and write $\eta_C:\Bbbk\to C$ for the coaugmentation,
	given by $\eta_C(a)=a1$.
	Let
	\[
	P(C):=\{c\in C\mid
	\Delta_C(c)=c\otimes1+1\otimes c\}
	\]
	and call it the primitive subspace of $C$. In addition, for a coalgebra $C$ and integers $r\geq 0$, define the iterated comultiplications  $\Delta_C^{[r]}:C\to C^{\otimes r}$ recursively by $\Delta_C^{[0]}=\varepsilon_C$ and
	\[
	\Delta_C^{[r]}
	=(\Delta_C^{[r-1]}\otimes\mathrm{id}_C)\circ\Delta_C.
	\]
	Thus $\Delta_C^{[1]}=\mathrm{id}_C$ and
	$\Delta_C^{[2]}=\Delta_C$.

	\subsection{Tensor coalgebras and cofreeness}\label{subsec:cofree-directed-unions}

	Let $V$ be a vector space.  The tensor coalgebra $T^c(V):=\bigoplus_{n\geq0}V^{\otimes n}$
has comultiplication
\[
\Delta([v_1|\cdots|v_n])
=\sum_{j=0}^n[v_1|\cdots|v_j]\otimes[v_{j+1}|\cdots|v_n],
\]
and counit given by the projection onto $\Bbbk$. Here we use the notation $[u_1|\cdots|u_n]=u_1\otimes\cdots\otimes u_n$ for simple tensors. It is connected with $$P(T^c(V))=V.$$ For each $n\geq0$, we write $\pi_n:T^c(V)\to V^{\otimes n}$ for the projection onto tensors of length $n$. We use the same notation for these projections on any tensor coalgebra. It is not hard to show that for any connected coalgebra $C$ and any linear map $f:C\to V$ satisfying $f(1)=0$ (or equivalently, $f\circ\eta_C=0$), there exists a unique coalgebra map $\Phi_f:C\to T^c(V)$ such that
	$\pi_1\circ\Phi_f=f$ \cite[Theorem~4.5.1]{Ra12}. Explicitly,
	\begin{equation}\label{eq:tensor-coalgebra-extension}
		\Phi_f(c)=\sum_{r\geq0}f^{\otimes r}(\Delta_C^{[r]}(c)).
	\end{equation}
	The term with $r=0$ is understood as $\varepsilon_C(c)1$. Since $C$ is connected and $f(1)=0$, it is easy to check that
the sum in the above expression is finite for every $c\in C$.

    \begin{definition}
      A connected coalgebra is called \emph{cofree} if it is isomorphic as a coalgebra to $T^c(V)$ for some vector space $V$.  
    \end{definition}
	
	We first record a presentation of a cofree coalgebra that fixes
	its primitive elements.
	
	\begin{proposition}\label{prop:cofree-primitives}
		Let $C$ be a connected coalgebra which is cofree.
		For any linear projection
		$\tau:C\to P(C)$ satisfying $\tau(1)=0$ and
		$\tau|_{P(C)}=\mathrm{id}_{P(C)}$,
		the coalgebra map
		\[
		\Phi_\tau:C\longrightarrow T^c(P(C))
		\]
		defined by formula~\eqref{eq:tensor-coalgebra-extension} is an isomorphism. Moreover, $\Phi_\tau(p)=p$ for every $p\in P(C)$.
	\end{proposition}
	
	To prove Proposition~\ref{prop:cofree-primitives}, we first establish
	the following triangularity property.
	
	\begin{lemma}
		\label{lem:tensor-coalgebra-triangularity}
		Let $V$ and $W$ be vector spaces, and let
		$F:T^c(V)\to T^c(W)$ be a coalgebra map.  Write
		$f:=F|_V:V\to W$ for its restriction to primitive elements. Let $T^c(f):T^c(V) \to T^c(W)$ be the coalgebra map that acts as $f^{\otimes n}$ on
		$V^{\otimes n}$ for $n\geq 0$. Then  
		\begin{equation}\label{eq:tensor-coalgebra-triangularity}
			F(t)-T^c(f)(t)
			\in\bigoplus_{0\leq j<n}W^{\otimes j}, \quad t\in V^{\otimes n}\quad(n\geq0).
		\end{equation} 
		Consequently, $F$ is injective (resp.\ surjective) if $f$ is
		injective (resp.\ surjective).
	\end{lemma}
	\begin{proof}
		The case $n=0$ follows from $F(1)=1$. By linearity, it suffices to establish \eqref{eq:tensor-coalgebra-triangularity} for simple tensors $t=[v_1|\cdots|v_n]$ with $n\geq1$. Put $h:=\pi_1\circ F$, so that $h(1)=0$.
		Formula~\eqref{eq:tensor-coalgebra-extension} and the deconcatenation comultiplication give
		\[
		\begin{aligned}
			F(t)
			&=\sum_{k=1}^{n}h^{\otimes k} \big(
			\Delta_{T^c(V)}^{[k]}(t) \big)\\
			&=\sum_{k=1}^{n}
			\sum_{0=i_0<\cdots<i_k=n}
			\bigotimes_{a=1}^{k}
			h\bigl([v_{i_{a-1}+1}|\cdots|v_{i_a}]\bigr)\\
			&=[f(v_1)|\cdots|f(v_n)]+\sum_{k=1}^{n-1}
			\sum_{0=i_0<\cdots<i_k=n}
			\bigotimes_{a=1}^{k}
			h\bigl([v_{i_{a-1}+1}|\cdots|v_{i_a}]\bigr).
		\end{aligned}
		\]
		Here the terms with an empty block vanish because $h(1)=0$.
		For $k=n$, the only splitting is into the $n$ singleton blocks
		$[v_1],\ldots,[v_n]$.  Since $F(v_a)=f(v_a)\in W$ and
		$\pi_1$ is the identity on $W$, we have $h([v_a])=f(v_a)$.
		Thus this splitting contributes $[f(v_1)|\cdots|f(v_n)]$.
		Each summand in the remaining sum has tensor length less than $n$, proving \eqref{eq:tensor-coalgebra-triangularity}.

		If $f$ is injective, the highest-length component of any nonzero
		element has nonzero image, so $F$ is injective. If $f$ is surjective, we prove surjectivity of $F$ by induction
on tensor length. Scalars lie in the image because $F(1)=1$.
For $n\geq1$ and $w\in\bigoplus_{j=0}^n W^{\otimes j}$,
choose $t\in V^{\otimes n}$ such that
$f^{\otimes n}(t)=\pi_n(w)$.
By \eqref{eq:tensor-coalgebra-triangularity},
$w-F(t)\in\bigoplus_{j=0}^{n-1}W^{\otimes j}$,
so it lies in the image of $F$ by induction.
Hence $w$ also lies in the image, and $F$ is surjective.
	\end{proof}
	
	\begin{proof}[Proof of Proposition~\ref{prop:cofree-primitives}]
		Choose a coalgebra isomorphism $\psi:T^c(V)\xrightarrow{\sim}C$.
		Its restriction $\psi|_V:V\to P(C)$ is a linear isomorphism.
		Since $\Phi_\tau(p)=p$ for every $p\in P(C)$, the composite $\Phi_\tau\circ\psi:T^c(V)\to T^c(P(C))$ restricts to the linear isomorphism $\psi|_V:V\to P(C)$.
		Lemma~\ref{lem:tensor-coalgebra-triangularity} therefore shows that
		$\Phi_\tau\circ\psi$ is an isomorphism, and hence so is $\Phi_\tau$.
	\end{proof}
	
	We next show that cofreeness is preserved under directed unions.
	
	\begin{proposition}
		\label{lem:directed-union-cofree}
		Let $C$ be a connected coalgebra. If $C$ is a directed union of cofree subcoalgebras, then $C$ is cofree.
	\end{proposition}
	
	\begin{proof}
Write $C=\bigcup_{\lambda\in\Lambda}C_\lambda$, where $\Lambda$
is a directed set, each $C_\lambda$ is a cofree subcoalgebra of $C$,
and $C_\lambda\subseteq C_\mu$ whenever $\lambda\leq\mu$.
Put $V=P(C)$ and choose a linear projection $\tau:C\to V$
satisfying $\tau(1)=0$ and $\tau|_V=\mathrm{id}_V$.
By the universal property of $T^c(V)$, $\tau$ determines
a unique coalgebra map $\Phi_\tau:C\to T^c(V)$.
It suffices to show that $\Phi_\tau$ is bijective.

Fix $\lambda\in\Lambda$ and put
$V_\lambda=P(C_\lambda)=C_\lambda\cap V$.
By Proposition~\ref{prop:cofree-primitives}, we may choose
a coalgebra isomorphism
$\theta_\lambda:T^c(V_\lambda)\to C_\lambda$
such that $\theta_\lambda(p)=p$ for every $p\in V_\lambda$.
Let $\iota_\lambda:C_\lambda\hookrightarrow C$ be the inclusion
and put
$F_\lambda:=\Phi_\tau\circ\iota_\lambda\circ\theta_\lambda:
T^c(V_\lambda)\to T^c(V)$.
We regard $T^c(V_\lambda)$ as a subcoalgebra of $T^c(V)$.
Clearly, the composite $F_\lambda$ restricts to the natural inclusion
$V_\lambda\hookrightarrow V$.
Lemma~\ref{lem:tensor-coalgebra-triangularity} therefore gives,
for every $n\geq1$ and every $t\in V_\lambda^{\otimes n}$,
\begin{equation}\label{eq:cofree-triangular}
F_\lambda(t)-t\in\bigoplus_{0\leq j<n}V^{\otimes j}.
\end{equation}

The injectivity assertion of
Lemma~\ref{lem:tensor-coalgebra-triangularity} shows that
$F_\lambda$ is injective for every $\lambda\in\Lambda$.
Since each $\theta_\lambda$ is an isomorphism and
$C=\bigcup_{\lambda\in\Lambda}C_\lambda$, the map $\Phi_\tau$
is injective.
To prove surjectivity, we show by induction on $n$ that
$V^{\otimes n}\subseteq\operatorname{im}\Phi_\tau$.
The case $n=0$ follows from $\Phi_\tau(1)=1$.
Let $n\geq1$ and suppose that
$V^{\otimes j}\subseteq\operatorname{im}\Phi_\tau$ for all $j<n$.
For any $t\in V^{\otimes n}$, directedness gives an index
$\lambda\in\Lambda$ such that $t\in V_\lambda^{\otimes n}$.
By \eqref{eq:cofree-triangular} and the induction hypothesis,
$F_\lambda(t)-t\in\operatorname{im}\Phi_\tau$.
Since $F_\lambda(t)\in\operatorname{im}\Phi_\tau$, we obtain
$t\in\operatorname{im}\Phi_\tau$.
Thus $\Phi_\tau$ is surjective.
\end{proof}

	\begin{lemma}\label{lem:graded-cofreeness}
		Let $C$ be a connected graded coalgebra which is cofree as a coalgebra.
		Then $C\cong T^c(P(C))$ as graded coalgebras.
		
	\end{lemma}
	\begin{proof}
		Choose a graded linear projection
		$\tau:C\to P(C)$ satisfying $\tau(1)=0$ and
		$\tau|_{P(C)}=\mathrm{id}_{P(C)}$.
		By Proposition~\ref{prop:cofree-primitives}, the resulting coalgebra
		map $\Phi_\tau:C\to T^c(P(C))$ is an isomorphism.
		Formula~\eqref{eq:tensor-coalgebra-extension} shows that $\Phi_\tau$
		is graded, proving the assertion.
	\end{proof}
	
	\begin{proposition}\label{lem:lift-cofree}
		Let $C$ be a filtered coalgebra such that $\gr C$ is a connected
		graded coalgebra which is cofree as a coalgebra.
		Then $C$ is cofree as a coalgebra.
	\end{proposition}
	\begin{proof}
		 Put $V=P(\gr C)$ with its induced grading $V=\bigoplus_{n\geq1}V_n$. By Lemma~\ref{lem:graded-cofreeness}, choose
		a graded coalgebra isomorphism
		\[
		\psi:\gr C\xrightarrow{\sim}T^c(V).
		\]
					Since $\gr C$ is connected graded, $C$ is connected. Equip $V$ and $T^c(V)$ with the filtrations induced by their gradings. For each $n\geq1$, choose a subspace $E_n\subseteq F_nC$ such that $F_nC=F_{n-1}C\oplus E_n$. The quotient map identifies $E_n$ with $(\gr C)_n=F_nC/F_{n-1}C$.
		We have $C=\Bbbk1\oplus\bigoplus_{n\geq1}E_n$.
		Define $f:C\to V$ by $f(1)=0$ and
		\[
		f(c)=(\pi_1\circ\psi)(c+F_{n-1}C)\in V_n
		\qquad c\in E_n\quad(n\geq1).
		\]
		Thus $f$ is filtered and $\gr f=\pi_1\circ\psi$.
		Since $C$ is connected, there is a unique coalgebra map $\Phi_f:C\to T^c(V)$ with $\pi_1\circ\Phi_f=f$. Since $\Delta_C^{[r]}$ and $f^{\otimes r}$ are filtered with respect to the tensor product filtrations for every $r\geq0$, formula~\eqref{eq:tensor-coalgebra-extension} shows that $\Phi_f$ is filtered.
		Under the canonical identification $\gr T^c(V)\cong T^c(V)$,
		its associated graded map satisfies
		\[
		\pi_1\circ\gr\Phi_f
		=\gr f
		=\pi_1\circ\psi.
		\]
		The uniqueness in the universal property of $T^c(V)$
		therefore gives $\gr\Phi_f=\psi$.
		Since $\psi$ is an isomorphism, $\Phi_f$ is a coalgebra
		isomorphism. Hence $C$ is cofree.
	\end{proof}
	
	\subsection{Locally finite case}\label{subsec:cofree-locally-finite}

We first prove the locally finite case of Theorem~\ref{thm:intro-cofree}.
	
	A graded vector space $V=\bigoplus_{n\geq0}V_n$  is called \emph{locally finite} if $\dim V_n<\infty$ for every $n$.
For such a vector space $V$, its \emph{graded dual} is the graded vector space
\[
V^\#:=\bigoplus_{n\geq0}V_n^*,
\qquad V_n^*:=\operatorname{Hom}_{\Bbbk}(V_n,\Bbbk).
\]
If $H$ is a locally finite connected graded Hopf algebra, then
$H^\#$ is a connected graded Hopf algebra whose multiplication and comultiplication are the graded transposes of the comultiplication and multiplication of $H$, respectively.
The canonical map $H\to H^{\#\#}$ is an isomorphism of
graded Hopf algebras.
By Lemma~\ref{thm:graded-specialization}, Lemma~\ref{lem:graded-cofreeness}, and graded duality, $H$ is free as an algebra if and only if $H^\#$
is cofree as a coalgebra.

	\begin{proposition}\label{prop:dual-locally-finite}
		Let $H$ be a locally finite connected graded Hopf algebra which is
		cofree as a coalgebra.  If $I\subseteq H$ is a coideal which is
		also a left or right ideal, then $H/I$ is cofree as a coalgebra.
	In particular, every quotient Hopf algebra of $H$ is cofree as a coalgebra.
\end{proposition}
	\begin{proof}
		We may assume that $I$ is a coideal which is also a left ideal of $H$; the right ideal case is analogous. Put $C:=H/I$ and give $H$ its degree filtration and $C$ the quotient filtration.
For $0\ne a\in H$, let $\operatorname{LH}(a)$ denote its highest-degree homogeneous component, and put
\[
\operatorname{LH}(I):=\operatorname{span}
\{\operatorname{LH}(a)\mid 0\ne a\in I\}.
\]
Under the canonical identification $\gr H\cong H$, the subspace $\gr I$ identifies with $\operatorname{LH}(I)$.
Thus $\operatorname{LH}(I)$ is a homogeneous coideal and a left ideal, and
\[
\gr C=\gr(H/I) \cong \gr H/ \gr I \cong H/\operatorname{LH}(I).
\]
By Proposition~\ref{lem:lift-cofree}, it therefore suffices to prove the assertion when $I$ is homogeneous. We assume this from now on; then $C=H/I$ is a locally finite connected graded coalgebra.

By Lemma~\ref{lem:graded-cofreeness} and graded duality, $H^\#$ is free as an algebra.
The canonical map $C^\#\to H^\#$ identifies $C^\#$ with a left coideal subalgebra of $H^\#$.
Theorem~\ref{thm:intro-free} therefore implies that $C^\#$
is free as an algebra.
By Lemma~\ref{thm:graded-specialization}, there is a positively graded, locally finite vector space $W$ such that $C^\#\cong T(W)$ as graded algebras.
Taking graded duals gives
\[
C\cong C^{\#\#}\cong T(W)^\#\cong T^c(W^\#)
\]
as graded coalgebras. Thus $C$ is cofree as a coalgebra.
\end{proof}
	
	\subsection{Proof of Theorem~\ref{thm:intro-cofree}}\label{subsec:proof-theorem-b}
	
	To prove Theorem~\ref{thm:intro-cofree}, we reduce the general case to the locally finite case using the following proposition.
Its proof draws on the ideas and multibrace operations developed by Loday and Ronco for cofree Hopf algebras \cite{LR06}.
\begin{proposition}\label{lem:cofree-locally-finite-approximation}
		Let $H$ be a connected graded Hopf algebra that is cofree as a coalgebra. Then it is a directed union of locally finite homogeneous Hopf subalgebras, each of which is cofree as a coalgebra.
	\end{proposition}
	\begin{proof}
		Put $V:=P(H)$ and use Lemma~\ref{lem:graded-cofreeness} to fix
		a graded coalgebra identification $H=T^c(V)$. Following Loday and Ronco
		\cite[Subsection~1.4]{LR06}, define
\[
M_{p,q}:V^{\otimes p}\otimes V^{\otimes q}\to V
\qquad(p,q\geq0)
\]
by $M_{p,q}(a\otimes b)=\pi_1(a*b)$, where $*$ denotes the product in $H$. Each $M_{p,q}$ is a graded linear map. The unit axioms imply
		\begin{equation}\label{eq:Map-M}
			M_{1,0}=M_{0,1}=\mathrm{id}_V,\qquad M_{0,0}=0,\qquad
			M_{p,0}=M_{0,p}=0\quad(p>1).
		\end{equation}
		
	Let $a=[a_1|\cdots|a_p]$ and $b=[b_1|\cdots|b_q]$ be simple tensors with $p+q>0$. Since the multiplication $\nabla:H\otimes H\to H$ is a coalgebra map, formula~\eqref{eq:tensor-coalgebra-extension} gives
\[
a*b=\nabla(a\otimes b)=\sum_{r\geq0}(\pi_1\circ\nabla)^{\otimes r}\bigl(\Delta_{H\otimes H}^{[r]}(a\otimes b)\bigr).
\]
Note that $(\pi_1\circ\nabla)^{\otimes r}\bigl(\Delta_{H\otimes H}^{[r]}(a\otimes b)\bigr)=0$ for $r=0$ or $r>p+q$.
It follows that
\begin{equation}\label{eq:multibrace-product}
a*b=\sum_{r=1}^{p+q}
\sum_{\substack{
p_1+\cdots+p_r=p,\ q_1+\cdots+q_r=q\\
p_k,q_k\geq0,\ p_k+q_k>0\ (1\leq k\leq r)}}
\bigl[M_{p_1,q_1}(a^{(1)}\otimes b^{(1)})\mid\cdots\mid
M_{p_r,q_r}(a^{(r)}\otimes b^{(r)})\bigr].
\end{equation}
Here $a^{(1)},\ldots,a^{(r)}$ are the consecutive blocks
of $a$ of lengths $p_1,\ldots,p_r$, respectively, and
$b^{(1)},\ldots,b^{(r)}$ are defined similarly using
$q_1,\ldots,q_r$. Empty blocks are identified with $1$.
		
		Let $U\subseteq V$ be a finite-dimensional homogeneous subspace and put
		$U_n=U\cap V_n$. Define $W(U)=\bigoplus_{n\geq1}W(U)_n\subseteq V$ recursively by
		\[
W(U)_n:=U_n+
\sum_{\substack{p,q\geq1,\ i_k,j_\ell\geq1\\
i_1+\cdots+i_p+j_1+\cdots+j_q=n}}
M_{p,q}\left(
\bigotimes_{k=1}^p W(U)_{i_k}\otimes
\bigotimes_{\ell=1}^q W(U)_{j_\ell}
\right).
\]
		For each $n$, this is a finite sum involving only components of degree
		less than $n$. Induction shows that every $W(U)_n$ is finite-dimensional.
		For all $p,q\geq0$, we have
\[
M_{p,q}\bigl(W(U)^{\otimes p}\otimes W(U)^{\otimes q}\bigr)
\subseteq W(U).
\]
For $p,q\geq1$, this follows from the defining recursion.
When $p=0$ or $q=0$, the operation $M_{p,q}$ is either the identity or the zero map by formula~\eqref{eq:Map-M}, so the inclusion also holds.
		Formula~\eqref{eq:multibrace-product} shows that $H_U=T^c(W(U))$ is a graded
		Hopf subalgebra of $H$. Note that $H_U$ is a locally finite connected graded Hopf algebra
which is cofree as a coalgebra.
		
		Finally, $U\subseteq U'$ implies $W(U)\subseteq W(U')$ by induction in
		the defining recursion. Hence $H_U,H_{U'}\subseteq H_{U+U'}$, so this
		family is directed. Every element of $T^c(V)$ is a finite sum of simple tensors whose factors are homogeneous vectors of $V$. Choosing $U$ to contain all these tensor factors ensures that the element belongs to $H_U$. Therefore $H=\bigcup_U H_U$.
	\end{proof}
	
		\begin{proof}[Proof of Theorem~\ref{thm:intro-cofree}]

		By Proposition~\ref{lem:cofree-locally-finite-approximation}, write
		$H=\bigcup_U H_U$ as a directed union of locally finite connected
		graded Hopf subalgebras that are cofree as coalgebras.  Let $I\subseteq H$ be a coideal which is also a left or right ideal. Then $H/I$ is a connected coalgebra and 
        \[ H/I=\bigcup\nolimits_U (H_U+I)/I \] 
        is a directed union of subcoalgebras. Since
\[
(H_U+I)/I\cong H_U/(I\cap H_U)
\]
as coalgebras, Proposition~\ref{prop:dual-locally-finite} implies that $(H_U+I)/I$ is cofree.
Applying Proposition~\ref{lem:directed-union-cofree} to this directed union, we conclude that $H/I$ is cofree.
\end{proof}

\section*{Acknowledgments}
The second-named author thanks Shuxiao Li of the Research Center for Mathematics and Interdisciplinary Sciences at Shandong University for helpful discussions in the fall of 2022 and for drawing his attention to \cite{Foi12}, which sparked his interest in the freeness and cofreeness of connected graded Hopf algebras. The authors were supported by the National Natural Science Foundation of China (NSFC) under Grant No. 12371039.

\section*{Declaration of AI Use}

The authors benefited from discussions with ChatGPT (OpenAI) during the development of this manuscript, including mathematical discussions and assistance with language editing  and LaTeX formatting. The authors take full responsibility for the  mathematical content, correctness, and integrity of the final manuscript,  including the verification of its statements, proofs, examples, and references.

	%\bibliographystyle{alpha}
	%\bibliographystyle{plain}
	%\bibliographystyle{abbrv}

	%\bibliography{references}

	\Addresses
\end{document}